\documentclass[10pt]{article}
\usepackage[utf8]{inputenc}
\usepackage[T1]{fontenc}
\usepackage{arxiv}

\usepackage{amsmath,amssymb,amsthm}
\usepackage{microtype}
\usepackage{enumitem}
\usepackage{needspace}
\usepackage[hidelinks,unicode]{hyperref}
\hypersetup{pdftitle={Sharp stability for restricted Cramér--Wold projections},
 pdfauthor={Alejandro Cholaquidis},pdfsubject={Probability and statistics}}
\renewcommand{\shorttitle}{\small Restricted Cram\'er--Wold projections}
\renewcommand{\headeright}{Preprint}
\renewcommand{\undertitle}{Preprint}
\allowdisplaybreaks[1]
\setlist{nosep,leftmargin=2.6em}
\numberwithin{equation}{section}
\newtheorem{theorem}{Theorem}[section]
\newtheorem{lemma}[theorem]{Lemma}
\newtheorem{proposition}[theorem]{Proposition}
\newtheorem{corollary}[theorem]{Corollary}
\theoremstyle{definition}
\newtheorem{definition}[theorem]{Definition}
\newtheorem{example}[theorem]{Example}
\newtheorem{assumption}[theorem]{Assumption}
\theoremstyle{remark}
\newtheorem{remark}[theorem]{Remark}

\newcommand{\Mstar}{M_*}
\newcommand{\R}{\mathbb{R}}
\newcommand{\Sph}{\mathbb{S}^{d-1}}
\newcommand{\cP}{\mathcal{P}}
\newcommand{\cF}{\mathcal{F}}
\newcommand{\supp}{\operatorname{supp}}
\newcommand{\Lip}{\operatorname{Lip}}
\newcommand{\eps}{\varepsilon}
\newcommand{\diam}{\operatorname{diam}}
\newcommand{\TV}{d_{\mathrm{TV}}}

\newcommand{\RSW}{\operatorname{RSW}}
\title{Sharp stability for restricted\\Cram\'er--Wold projections}
\author{Alejandro Cholaquidis\\
\normalfont Centro de Matem\'atica, Facultad de Ciencias\\
\normalfont Universidad de la Rep\'ublica, Montevideo, Uruguay\\
\normalfont\texttt{acholaquidis@cmat.edu.uy}}
\date{December 19, 2026}

\begin{document}
\maketitle
\begin{abstract}
Projections along the directions of any open cap determine a probability
law on the unit ball in $\R^d$, $d\ge2$. We study how errors in these
projections affect recovery of the law, measuring both errors in the
$1$-Wasserstein distance. A uniform H\"older bound holds exactly when
the observed directions and their opposites are dense in the sphere.
If they miss an open cap but satisfy a Remez inequality for homogeneous
polynomials, the worst reconstruction error for projection error at
most $\eps$ is of order $1/\log(1/\eps)$ as $\eps\downarrow0$.

The lower bound comes from conditioning a random sum on parity.
The two resulting laws are one lattice step apart in $W_1$, yet their observed
projections are exponentially close in total variation. On nontrivial
Sobolev balls of order $s\ge0$, the logarithmic exponent becomes $s+1$.
We also study samples in which each observation gives a direction and
one projection of an independent draw. Suppose the support of the design
leaves an angular gap and the design satisfies a lower mass condition
on a subset with finite Remez constant. The minimax rates are $(\log n)^{-1}$
and $(\log n)^{-(s+1)}$. A planar Cantor set provides an example
with a singular design.
\end{abstract}


\section{Introduction}\label{sec:intro}

Consider a random point in the unit disk. Its projections along
$u=(\cos t,\sin t)$ for $0\le t<\pi$ determine its law by the
Cram\'er--Wold theorem \cite{CramerWold}. The same is true if we
restrict $t$ to any interval of positive length. The difference
appears when the projected laws are known only up to an error $\eps$
in $W_1$. With the full half-circle, the worst error in the joint law
is of order $\sqrt{\eps}$. On any fixed interval of length strictly
between $0$ and $\pi$, it is of order $1/\log(1/\eps)$.

Let $d\ge2$ and let $\cP(B_R)$ denote the probability laws on the closed
ball of radius $R>0$ centered at the origin in $\R^d$. For $X\sim\mu$,
write $\pi_u\mu$ for the law of $\langle u,X\rangle$. Bobkov and
G\"otze \cite[Theorem~1.1 and (1.6)]{BG} proved that for
$\mu,\nu\in\cP(B_R)$,
\begin{equation}\label{eq:BG-intro}
W_1(\mu,\nu)
\le C_{\mathrm{BG}} R^{1-\alpha_d}
\left(\sup_{u\in\mathbb S^{d-1}}
W_1(\pi_u\mu,\pi_u\nu)\right)^{\alpha_d},
\qquad \alpha_d=\frac{2}{d+2}.
\end{equation}
One can take $C_{\mathrm{BG}}=18$. Niles-Weed and Shkrob \cite{NS}
proved that the exponent in \eqref{eq:BG-intro} is optimal for every
$d\ge2$. We ask what remains of this estimate when $u$ ranges over
a nonempty subset $A$ of the sphere.

For compactly supported probability measures, a set of directions identifies
all laws precisely when it is not contained in the zero set of a nonzero
homogeneous polynomial. See B\'elisle, Mass\'e and Ransford \cite{BMR}
and the sharp theorem of Cuesta-Albertos, Fraiman and Ransford \cite{CFR}.
A complementary sequential result was obtained in joint work with
Hern\'andez-Banadik \cite{CH}. If, along every direction in
a set of positive surface measure, the projected laws converge weakly to
one-dimensional limits that have moments of all orders and are determined
by their moments, then the multivariate laws converge weakly to the unique
law realizing those projections.

Even in the plane, where every infinite set of directions determines
a compactly supported law, this criterion says little about the error.
The distinction is easiest to see by considering a missing line.
We shall construct two laws a distance of order $R/m$ apart whose
projections outside a fixed neighborhood of that line differ by at most
$R2^{-m}$. The construction works in every dimension.
\subsection{Main results}

The projections along $u$ and $-u$ are reflections of one another
and vary continuously with $u$. We can therefore replace $A$ by
$A^\pm=\overline{A\cup(-A)}$ without changing
\[
 \Delta_A(\mu,\nu)=\sup_{u\in A}W_1(\pi_u\mu,\pi_u\nu).
\]
The largest error compatible with projection error at most $\eps$ is
\[
 \omega_{A,R}(\eps):=\sup\bigl\{W_1(\mu,\nu):
 \mu,\nu\in\cP(B_R),\ \Delta_A(\mu,\nu)\le\eps\bigr\},
 \qquad \eps\ge0.
\]
We say that $A$ leaves an \emph{angular gap} if $A^\pm\ne\Sph$.
The size of the gap enters our lower bound through
\[
 \gamma(A)=\max_{v\in\Sph}\inf_{u\in A}\sqrt{1-\langle u,v\rangle^2}.
\]
This is the sine of the largest angle a line can make with its nearest
observed line, allowing limits. In particular, $\gamma(A)>0$ precisely
when there is a gap.

For the upper bound we ask how well the values of a homogeneous
polynomial on $A$ control its values on the sphere. Write $\Lambda(A)$
for the least constant such that
$\sup_{\Sph}|p|\le\Lambda(A)^m\sup_A|p|$ for every homogeneous
polynomial of degree $m\ge1$. It is finite whenever $A^\pm$ has
positive normalized surface measure $\sigma$ (Lemma~\ref{lem:remez}).
Example~\ref{ex:cantor} shows why we use the polynomial condition.

Throughout, $\lesssim$ and $\asymp$ denote one-sided and two-sided
bounds up to positive constants. Subscripts indicate their dependence.

\begin{theorem}\label{thm:main}
Assume that $\Lambda(A)<\infty$ and that $A$ leaves an angular gap. There are
constants $c_d,C_d>0$ such that, for $0<\eps\le R/2$,
\[
c_d\gamma(A)\frac{R}{1+\log(R/\eps)}
\le \omega_{A,R}(\eps)
\le C_d\Lambda(A)\frac{R}{1+\log(R/\eps)}.
\]
In particular,
\[
\omega_{A,R}(\eps)\asymp_{d,A}
\frac{R}{1+\log(R/\eps)}.
\]
\end{theorem}

For fixed $A$, recovering the law to accuracy $\delta\ll R$ thus
requires projection errors exponentially small in $R/\delta$.
The constants need not have the same dependence on $A$. For instance,
if we remove two opposite caps from the sphere and let their radii
decrease to zero, $\gamma(A)$ tends to zero while $\Lambda(A)\ge1$.

The lower bound uses only the gap. This gives a criterion for
H\"older stability that applies to arbitrary sets of directions.

\begin{theorem}\label{thm:dichotomy}
Let $A\subseteq\Sph$ be nonempty and fix $R>0$. There exist
$C<\infty$ and $\alpha>0$ such that
\[
 W_1(\mu,\nu)\le C R^{1-\alpha}\Delta_A(\mu,\nu)^\alpha
 \qquad\text{for all }\mu,\nu\in\cP(B_R)
\]
if and only if $A^\pm=\Sph$. In that case one may take $C=18$ and
$\alpha=2/(d+2)$. Dilation gives the same constants for every $R>0$.
\end{theorem}

\subsection{Random projections and smooth densities}

Suppose now that we observe just one scalar response for each sampled
direction. Each response comes from a fresh draw from $\mu$. More
precisely, we observe the pairs $(U_i,Y_i)$ in the model
\begin{equation}\label{eq:experiment-intro}
U_i\stackrel{\mathrm{iid}}\sim\rho,
\qquad X_i\stackrel{\mathrm{iid}}\sim\mu,
\qquad Y_i=\langle U_i,X_i\rangle,
\qquad i=1,\ldots,n,
\end{equation}
where the two samples are independent. The lower bound depends on
all directions that can occur. For estimation we can use just a
subset $A_0$ on which nearby directions occur often enough.
Specifically, Assumption~\ref{ass:partition} asks for known partitions
of $A_0$ into cells of diameter at most $h$ and probability at least
$c_0h^{d-1}$ for $0<h<h_0$. The estimator does not require $\rho$.

\begin{theorem}
\label{thm:minimax-intro}
In experiment~\eqref{eq:experiment-intro}, let $A$ be a Borel set
with $\rho(A)=1$ that leaves an angular gap. Suppose that
Assumption~\ref{ass:partition} holds on $A_0\subseteq A$ with constants
$c_0,h_0$ and that $\Lambda(A_0)<\infty$. Then for every $n\ge1$,
\[
\inf_{\widehat\mu_n}
\sup_{\mu\in\mathcal P(B_R)}
\mathbb E_\mu W_1(\widehat\mu_n,\mu)
\asymp
\frac{R}{\log(en)}.
\]
\end{theorem}
Here and in the statistical part of Theorem~\ref{thm:sob-intro},
the comparison constants may depend on $d,A,A_0,c_0,h_0$ and, for
smooth densities, on $s,M$.

Regularity changes the logarithmic exponent. Let $\cF_{s,M}(R)$ be the
laws with densities $f$ supported in $B_R$ such that
$\|R^df(R\,\cdot)\|_{H^s(\R^d)}\le M$, and write
$\omega^{(s,M)}_{A,R}$ for the corresponding restricted modulus.
Let $\Mstar=M_*(d,s)$ denote the smallest $H^s$ norm of a probability
density supported in $B_1$. Section~\ref{sec:sobolev} shows that the
minimum is attained by exactly one density.

\begin{theorem}\label{thm:sob-intro}
Assume that $\Lambda(A)<\infty$ and $A^\pm\ne\Sph$. For every $s\ge0$
and every fixed $\Mstar<M<\infty$,
\[
 \omega^{(s,M)}_{A,R}(\eps)
 \asymp_{d,s,A,M}\frac{R}{[1+\log(R/\eps)]^{s+1}},
 \qquad 0<\eps\le R/2.
\]
Under the design assumptions of Theorem~\ref{thm:minimax-intro},
\[
 \inf_{\widehat\mu_n}\sup_{\mu\in\cF_{s,M}(R)}
 \mathbb E_\mu W_1(\widehat\mu_n,\mu)
 \asymp\frac{R}{[\log(en)]^{s+1}},
 \qquad n\ge1.
\]
\end{theorem}

\subsection{Ideas of the proofs}

The two lower bounds come from the same pair of laws. Toss $m$ fair
coins and take one step along a missing line for each head. Add
independent noise perpendicular to that line at each toss. Condition
first on an even number of heads and then on an odd number. The noise
does not affect the position along the line, so the two laws occupy
alternating lattice sites in that projection. Flipping the first coin
couples them at a cost of exactly one step.

In an observed direction the noise makes a single step hard to detect.
The difference of the two conditional laws is a convolution power,
up to normalization. This gives a projected total variation distance
at most $2^{-m}$ and hence a distance at most $n2^{-m}$ for the whole
sample. Taking $m$ just above $\log_2 n$ gives the statistical lower
bound. To treat smooth densities we convolve with a kernel whose
oscillation changes sign over one step. A sine test then distinguishes
the two parities even after smoothing.

For the upper bound, the difference of the projected moments of order
$m$ is a homogeneous polynomial in the direction. Extending its bound
from $A$ to the sphere costs a factor $\Lambda(A)^m$. Summing the
moment series allows us to control frequencies up to order
$\log(1/\eps)$ on the unit ball. At a cutoff $T$ the smoothing error
is of order $T^{-1}$. For densities in a fixed $H^s$ ball, duality
with $H^1$ improves this to $T^{-(s+1)}$.

\subsection{Related work}

For full angular data, Boedihardjo \cite{Boe} obtained sharp empirical
bounds for max-sliced distances and Carlier, Figalli, M\'erigot and
Wang \cite{CFMW} compared averaged sliced and standard $W_1$. Zighem \cite{Zighem}
obtained sharp exponents for both sliced and max-sliced comparisons on
a fixed ball for every $p\ge1$. Terzioglu and Murray \cite{TM}
consider the $k$-plane transform and H\"older comparisons involving $W_2$
under full angular information. Davison \cite{Davison} gave an early
spectral analysis of limited-angle Radon inversion. Quinto \cite{Quinto}
described the microlocal effect of missing data for the X-ray transform,
and Caro, Dos Santos Ferreira and Ruiz \cite{Caro} proved stability
estimates for restricted Radon data.

A related exponent occurs in Lim and Zhang
\cite{LZ}. They control directional Lipschitz payoffs
from errors in basket-call prices. In their missing-direction setting
the logarithmic power is also $s+1$ for suitable Sobolev balls.
The square-root dependence of projected $W_1$ on the uniform error
in call prices preserves the logarithmic exponent.\footnote{For laws
$P,Q$ on $[-R,R]$, let $C_P(t)=\int(x-t)_+\,dP(x)$ and
$\eta=\sup_{|t|\le R}|C_P(t)-C_Q(t)|$. For $b>0$,
$[C_P(t)-C_P(t+b)]/b$ averages $1-F_P$ over $[t,t+b]$.
For $G=1-F_P$ and $u\ge0$, monotonicity and $G=0$ on $[R,\infty)$ give
$\int_{-R}^R|G(t)-G(t+u)|\,dt=\int_{-R}^{-R+u}G(t)\,dt\le u$.
Thus the average's $L^1([-R,R])$ distance to $1-F_P$ is at most
$b^{-1}\int_0^b u\,du=b/2$.
The two averages differ by at most $2\eta/b$ since both calls vanish
above $R$. Hence $W_1(P,Q)\le b+4R\eta/b$, giving $4\sqrt{R\eta}$
after optimization.} Thus their
directional lower bound also yields a lower bound for $W_1$ where the
hypotheses overlap. Our upper bound controls the joint law even for
countable direction sets whose symmetrized closure has positive surface
measure. The parity construction controls projected
total variation, which is needed for the two-point argument below.

Khalfin and Klebanov \cite{KhalfinKlebanov} studied separation of
measures with matching marginals. Zaitsev \cite{Zaitsev} showed that
uniformly small one-dimensional Kolmogorov distances can coexist with
a large multivariate Kolmogorov distance. Entropy arguments of Mandache
\cite{Mandache} and Di Cristo and Rondi \cite{DiCristoRondi} give
exponential instability in elliptic inverse problems. In the present
setting the explicit parity construction provides both a lower bound
in $W_1$ and an upper bound on projected total variation for the same
pair of probabilities. The latter is useful because an observation in
\eqref{eq:experiment-intro} includes the direction itself.

\section{Preliminaries}
\label{sec:setting}

Distances on $\R^d$ and on the sphere are Euclidean unless specified.
No measurability of $A$ is needed for the deterministic bounds, since
$A^\pm$ is closed. We take $A$ Borel when assigning it probability.
For a Borel set $K$, let $\cP(K)$ denote the Borel probabilities giving $K$ mass one.
For $u\in\Sph$, set $\pi_u(x):=\langle u,x\rangle$ and
$\pi_u\mu:=(\pi_u)_\#\mu$, where $T_\#\mu:=\mu\circ T^{-1}$ denotes
push-forward. We use $(x)_+=\max\{x,0\}$ and
$\log_+(x):=\max\{\log x,0\}$ for
$x>0$. If $E\subset\R^d$ is measurable, $|E|$ denotes its Lebesgue
measure.

For finite signed measures and integrable functions we use the Fourier
convention $\widehat\eta(t):=\int e^{-i\langle t,x\rangle}\,d\eta(x)$ and
$\widehat f(t):=\int e^{-i\langle t,x\rangle}f(x)\,dx$, with inverse
transform denoted by $\check f$. For $\mu,\nu\in\cP(B_R)$ write
$\Phi:=\widehat\mu-\widehat\nu$. The Lipschitz seminorm is
$\|f\|_{\Lip}:=\sup_{x\ne y}|f(x)-f(y)|/\|x-y\|$, and we use the
Kantorovich--Rubinstein identity
$W_1(\mu,\nu)=\sup_{\|f\|_{\Lip}\le1}\int f\,d(\mu-\nu)$. In dimension one,
$W_1(\alpha,\beta)=\int_\R|F_\alpha(t)-F_\beta(t)|\,dt$, where
$F_\alpha(t):=\alpha(( -\infty,t])$. For a signed measure $\eta$,
$\|\eta\|_{\mathrm{var}}$ is its total variation norm and
$\TV(P,Q):=\tfrac12\|P-Q\|_{\mathrm{var}}$. Convolution satisfies
$\|\eta*\zeta\|_{\mathrm{var}}\le
\|\eta\|_{\mathrm{var}}\|\zeta\|_{\mathrm{var}}$. If $P,Q$ are supported
in a set of diameter $D$, then $W_1(P,Q)\le D\,\TV(P,Q)$.

\begin{remark}\label{rem:sym}
Since $\pi_{-u}\mu$ is the image of $\pi_u\mu$ under $t\mapsto-t$, we
have $W_1(\pi_{-u}\mu,\pi_{-u}\nu)=W_1(\pi_u\mu,\pi_u\nu)$.
Coupling the projections of the same random vector gives
$W_1(\pi_u\mu,\pi_v\mu)\le R\|u-v\|$ for $\mu\in\cP(B_R)$.
Thus $u\mapsto W_1(\pi_u\mu,\pi_u\nu)$ is $2R$-Lipschitz and
$\Delta_A=\Delta_{A^\pm}$. This reduction applies to the deterministic
supremum. In the statistical experiment we retain the given design law.
\end{remark}

\begin{proposition}
\label{prop:modulus}
For every $A$ and $R>0$, the function $\eps\mapsto\omega_{A,R}(\eps)$ is
nondecreasing, takes values in $[0,2R]$, and satisfies the exact scaling
identity $\omega_{A,R}(\eps)=R\,\omega_{A,1}(\eps/R)$. If $A$ separates
the probability measures on $B_R$ (i.e., equality of all projections
along $A$ implies equality), then
$\lim_{\eps\downarrow0}\omega_{A,R}(\eps)=0$.
\end{proposition}

\begin{proof}
Monotonicity and the bound $\omega_{A,R}\le2R$ are immediate. If
$S_R(x)=x/R$, then both $W_1$ and every projected $W_1$ are divided by
$R$ under push-forward by $S_R$. Taking suprema gives
$\omega_{A,R}(\eps)=R\omega_{A,1}(\eps/R)$. It remains to prove the
last claim. If it failed there would be $\eps_n\downarrow0$ and
$\mu_n,\nu_n\in\cP(B_R)$ with
$\Delta_A(\mu_n,\nu_n)\le\eps_n$ and $W_1(\mu_n,\nu_n)\ge c>0$. By
compactness of $\cP(B_R)$ in the weak topology we may extract
$\mu_n\Rightarrow\mu$, $\nu_n\Rightarrow\nu$. Uniform compact support
upgrades this to $W_1$-convergence. For each $u\in A$, continuity of
$W_1$ along $W_1$-convergent sequences gives
$W_1(\pi_u\mu,\pi_u\nu)=\lim_nW_1(\pi_u\mu_n,\pi_u\nu_n)=0$, hence
$\mu=\nu$ by separation, contradicting
$W_1(\mu,\nu)=\lim W_1(\mu_n,\nu_n)\ge c$.
\end{proof}

\subsection{Geometric regimes}\label{subsec:regimes}

We first recall the algebraic condition for identification. We then
give two sufficient conditions for explicit rates of stability.

\emph{(1) Failure of identification.} For a nonzero real homogeneous polynomial
$p$, put $Z(p)=\{u\in\Sph:p(u)=0\}$. If $A\subset Z(p)$, there are
distinct compactly supported measures with equal projections on $A$
\cite{CFR,BMR}. Dilation gives $\omega_{A,R}(0)>0$ for every $R>0$.

For later use, there is a direct construction on any open ball $B$.
Take a real $\phi\in C_c^\infty(B)$ with $\int\phi=1$ and let
$g=p(\partial)\phi$. The degree $k$ of $p$ is positive since $A$ is
nonempty. As $\widehat g(\xi)=i^kp(\xi)\widehat\phi(\xi)$,
we have $\int g=0$ and $g\not\equiv0$ (use $\widehat\phi(0)=1$).
For $u\in A$ the Fourier transform of $\pi_u(g\,dx)$ vanishes on
$\R$, so this signed projection is zero. Adding and subtracting a
small multiple of $g$ from a smooth probability density supported in
$B$ and positive on $\supp g$ gives the desired pair.

\begin{proposition}
\label{cor:finite}
For every nonempty finite $A\subset\Sph$, $d\ge2$, there are distinct finitely
supported probability laws in $B_R$ with identical projections along $A$.
\end{proposition}

\begin{proof}
Write $A=\{u_1,\ldots,u_k\}$ and choose nonzero $z_j\perp u_j$
with $\|z_j\|=R3^{-j}$. All subset sums of the $z_j$ are distinct,
since each length exceeds the sum of the later lengths. They lie in
$B_R$. The uniform laws on the sums with respectively even and odd
cardinality have disjoint supports. Toggling membership of index $j$
pairs the two families without changing projection along $u_j$.
\end{proof}

\begin{remark}
Algebraically, the finite set lies in the zero set of
$u\mapsto\prod_j\langle z_j,u\rangle$. See also Gilbert \cite{Gilbert}.
The construction in Proposition~\ref{cor:finite} uses $2^{k-1}$ atoms
per law for $k$ directions. Heppes' theorem \cite{Heppes,FMR} fixes
the number of atoms first. A law with at most $k$ atoms is determined by its projections onto
$k+1$ subspaces if each pair of subspaces spans $\R^d$. In the plane
one may use $k+1$ distinct lines. For $d>2$ the pairwise spanning
condition cannot hold for lines, but it holds for distinct hyperplanes.
\end{remark}

\emph{(2) Qualitative identification.} If $A$ lies in no such $Z(p)$,
equality of projections implies equality of all moments. Indeed, for
each $k\ge1$ the polynomial
$u\mapsto\int\langle u,x\rangle^k\,d(\mu-\nu)(x)$ vanishes on $A$,
hence identically. Its coefficients give all mixed moments of degree
$k$. Polynomial approximation on $B_R$ now gives $\mu=\nu$.
This compact-support case of \cite{CFR} and
Proposition~\ref{prop:modulus} give a uniform modulus tending to zero.

\emph{(3) Finite Remez constant.} If $\Lambda(A)<\infty$, the upper
bound is logarithmic. Lemma~\ref{lem:remez} gives
$\Lambda(A)\le4d/\sigma(A^\pm)$ whenever $\sigma(A^\pm)>0$.
Finiteness does not require positive surface measure, even for closed
sets with a gap (Example~\ref{ex:cantor}).
If $A$ is determining but $\Lambda(A)=\infty$,
Proposition~\ref{prop:modulus} still gives $\omega_{A,R}(\eps)\to0$,
although the argument below gives no upper rate.

\emph{(4) Full angular closure.} If $A^\pm=\Sph$, then
$\Delta_A=\Delta_{\mathbb S^{d-1}}$ by Remark~\ref{rem:sym} and
\eqref{eq:BG-intro} applies. Even a countable set may have this property.

\section{The logarithmic upper bound}\label{sec:upper}

\subsection{A spherical Remez inequality}

\begin{definition}\label{def:remez}
Let $\Lambda(A)$ be the least $\Lambda\ge1$ such that
\[
 \sup_{u\in\Sph}|p(u)|\le\Lambda^m\sup_{u\in A}|p(u)|
\]
for every real homogeneous polynomial $p$ of degree $m\ge1$.
Set $\Lambda(A)=\infty$ if there is no such constant.
\end{definition}

The pointwise supremum is the one used in $\Delta_A$. In particular,
$\Lambda(A)=\Lambda(A^\pm)$ by continuity and homogeneity, and
$\Lambda(A)=1$ whenever $A^\pm=\Sph$.

We use the following form of the multivariate Remez inequality of
Brudnyi and Ganzburg \cite{BrudnyiGanzburg}.  If $V\subset\R^d$ is a
convex body, $E\subset V$ is measurable with
$\lambda=|E|/|V|>0$, and $p$ is a real polynomial of degree at most
$m$, then
\begin{equation}\label{eq:BGanzburg}
\|p\|_{L^\infty(V)}
\le
T_m\!\left(
\frac{1+(1-\lambda)^{1/d}}
     {1-(1-\lambda)^{1/d}}
\right)
\|p\|_{L^\infty(E)},
\end{equation}
where $T_m$ is the Chebyshev polynomial of degree $m$.

\begin{lemma}\label{lem:remez}
If $\sigma(A^\pm)>0$ then $\Lambda(A)\le4d/\sigma(A^\pm)$.
\end{lemma}

\begin{proof}
Use \eqref{eq:BGanzburg} with $V=B_1$ and the cone
$E=\{ru:u\in A^\pm,\ 0<r\le1\}$. Polar coordinates give
$\lambda=|E|/|B_1|=\sigma(A^\pm)$. Write $K_m$ for the Chebyshev
factor in \eqref{eq:BGanzburg}. For homogeneous $p$ of degree $m$,
continuity and homogeneity give
\[
 \sup_{\Sph}|p|=\sup_{B_1}|p|
 \le K_m\operatorname*{ess\,sup}_{E}|p|
 \le K_m\sup_E|p|=K_m\sup_A|p|.
\]
Since $1-(1-\lambda)^{1/d}\ge\lambda/d$ and $T_m(x)\le(2x)^m$
for $x\ge1$, we have $K_m\le(4d/\lambda)^m$.
\end{proof}

\subsection{Propagation of smallness for characteristic functions}

\begin{lemma}\label{lem:char}
Let $\mu,\nu\in\cP(B_R)$ and $\Delta=\Delta_A(\mu,\nu)$. If
$\Lambda(A)<\infty$, then for all $t\in\R^d$,
\[
|\Phi(t)|\le\Delta\,\Lambda(A)\,\|t\|\,
e^{\Lambda(A)R\|t\|}.
\]
\end{lemma}

\begin{proof}
For $m\ge1$ let $q_m(u)=\int\langle u,x\rangle^m\,d(\mu-\nu)(x)$, a
homogeneous polynomial of degree $m$ in $u$. Since $z\mapsto z^m$ is
$mR^{m-1}$-Lipschitz on $[-R,R]$, one-dimensional Kantorovich duality
gives $|q_m(u)|\le mR^{m-1}\Delta$ on $A$.
Definition~\ref{def:remez} thus gives
$\sup_{\Sph}|q_m|\le\Lambda(A)^m mR^{m-1}\Delta$. Writing $t=ru$ and
summing the absolutely convergent Taylor series of both characteristic
functions,
\[
|\Phi(ru)|
\le\sum_{m\ge1}\frac{r^m}{m!}\sup_{\Sph}|q_m|
\le\Delta\sum_{m\ge1}\frac{mR^{m-1}(\Lambda(A)r)^m}{m!}
=\Delta\,\Lambda(A)\,r\,e^{\Lambda(A)Rr}.\qedhere
\]
\end{proof}

\subsection{Band-limited smoothing in Kantorovich duality}

Fix a Schwartz probability density $w\ge0$ on $\R^d$ with
$\supp(\widehat w)\subset B_1$, $\widehat w(0)=1$, $|\widehat w|\le1$
and $\kappa_d:=\int\|x\|w(x)\,dx<\infty$. For instance, take
$w=c|\check\varphi|^2$ with a fixed nonzero smooth $\varphi$ supported
in the interior of $B_{1/2}$ and choose $c$ to normalize the integral.
The support claim follows by convolution in the Fourier domain.

\begin{lemma}\label{lem:smoothing}
There is $C_d>0$ such that for all $\mu,\nu\in\cP(B_R)$ and $T>0$,
\[
W_1(\mu,\nu)\le
\frac{C_d}{T}
+C_dR^{d/2}
\left(\int_{\|t\|\le T}\frac{|\Phi(t)|^2}{\|t\|^2}\,dt\right)^{1/2}.
\]
\end{lemma}

\begin{proof}
Take a real $1$-Lipschitz function $f$ on $\R^d$ and subtract $f(0)$.
Let $\psi$ be a smooth cutoff equal to one on $B_R$, supported in
$B_{2R}$, with $0\le\psi\le1$ and $\|\nabla\psi\|_\infty\le C/R$.
Then $g=f\psi$ equals $f$ on the two supports, and $|f|\le2R$ on
$B_{2R}$. The product rule for weak derivatives gives
$\|\nabla g\|_\infty\le C$ and $\int|\nabla g|^2\le C_dR^d$.

We smooth the test function, keeping the two measures supported in the
original ball. Let $w_T(x)=T^dw(Tx)$ and $g_T=g*w_T$. Since $w$ has finite first moment,
$\|g-g_T\|_\infty\le C\kappa_d/T$, so
\[
\Bigl|\int g\,d(\mu-\nu)-\int g_T\,d(\mu-\nu)\Bigr|\le\frac{C_d}{T}.
\]
Moreover $\widehat{g_T}=\widehat g\cdot\widehat w(\cdot/T)$ vanishes for
$\|t\|>T$. As $g_T$ is continuous and $\widehat{g_T}\in L^1$,
Fourier inversion and Fubini give
\[
\int g_T\,d(\mu-\nu)
=\frac{1}{(2\pi)^d}\int_{\|t\|\le T}
\widehat g(t)\,\widehat w(t/T)\,\overline{\Phi(t)}\,dt.
\]
Using $|\widehat w|\le1$ and Cauchy--Schwarz with the factors
$\|t\|$ and $\|t\|^{-1}$ gives
\[
\left|\int g_T\,d(\mu-\nu)\right|
\le C_d
\left(\int |\widehat g(t)|^2\|t\|^2dt\right)^{1/2}
\left(\int_{\|t\|\le T}\frac{|\Phi(t)|^2}{\|t\|^2}dt\right)^{1/2}.
\]
Here $\Phi(0)=0$ and $|\Phi(t)|\le2R\|t\|$, so the quotient causes
no divergence at zero. By Plancherel the first factor is at most
$C_dR^{d/2}$, since
$\int |\widehat g(t)|^2\|t\|^2dt=(2\pi)^d\int|\nabla g|^2$.
Adding the smoothing error and taking the supremum over $f$ proves
the claim.
\end{proof}

\subsection{Proof of the upper bound}

\begin{theorem}\label{thm:upper}
If $\Lambda(A)<\infty$, then for all $\mu,\nu\in\cP(B_R)$,
\[
W_1(\mu,\nu)\le
C_dR\min\left\{1,\;
\frac{\Lambda(A)}{1+\log_+\!\bigl(R/\Delta_A(\mu,\nu)\bigr)}\right\},
\]
with the convention that the right-hand side is $0$ when
$\Delta_A(\mu,\nu)=0$. In particular, by Lemma~\ref{lem:remez}, the
bound holds with $\Lambda(A)\le 4d/\sigma(A^\pm)$ whenever
$\sigma(A^\pm)>0$. Under the theorem's hypothesis, zero discrepancy
implies equality of the laws.
\end{theorem}

\begin{proof}
Dilation by $1/R$ divides both $W_1$ and $\Delta_A$ by $R$ and
leaves $\Lambda(A)$ unchanged. We may therefore take $R=1$. Write
$\Delta=\Delta_A(\mu,\nu)$ and $\Lambda=\Lambda(A)$. If $\Delta=0$,
Lemma~\ref{lem:char} gives $\Phi\equiv0$, hence $\mu=\nu$. If
$\Delta\ge1$, the assertion follows from $W_1\le2$ after increasing the
constant. Assume $0<\Delta<1$ and set $x=\log(1/\Delta)$.

Lemmas~\ref{lem:char} and~\ref{lem:smoothing} imply, for $T\ge1$,
\[
W_1(\mu,\nu)
\le\frac{C_d}{T}
+C_d\Delta\Lambda T^{d/2}e^{\Lambda T}.
\]
If $x\le4\Lambda$, then
$\Lambda/(1+x)\ge\Lambda/(1+4\Lambda)\ge1/5$ and the desired estimate again follows from
$W_1\le2$. If $x>4\Lambda$, choose $T=x/(2\Lambda)>2$. The first term
is $2C_d\Lambda/x$, while the second is bounded by
\[
C_d\Lambda\left(\frac{x}{2\Lambda}\right)^{d/2}e^{-x/2}
\le \frac{C_d'\Lambda}{x},
\]
because $\Lambda\ge1$ and $x^{d/2+1}e^{-x/2}$ is bounded on
$(0,\infty)$. Thus
$W_1(\mu,\nu)\le C_d\Lambda/(1+x)$. Rescaling proves the theorem.
\end{proof}

\begin{remark}
On the unit ball, full angular information gives
$|\Phi(t)|\le\|t\|\Delta_{\mathbb S^{d-1}}$ by coupling. Substitution in
Lemma~\ref{lem:smoothing} and optimization in $T$ recover the exponent
$2/(d+2)$ of \cite{BG}, with a dimension-dependent constant.
For restricted directions the exponential factor in
Lemma~\ref{lem:char} limits the useful frequencies to order
$\log(1/\Delta)/\Lambda(A)$. At this scale the smoothing error
$C_d/T$ in Lemma~\ref{lem:smoothing} gives the reciprocal logarithm.
\end{remark}

\section{The lower bound via parity mixtures}\label{sec:lower}
Choose a line through the origin as far as possible from the observed
lines, and let $v$ be a unit vector along it. Such a choice exists by
compactness, since the angle to the nearest line in $A^\pm$ varies
continuously. Throughout this section $\gamma(A)>0$. Thus for $u\in A$,
\[
 \|u-\langle u,v\rangle v\|\ge\gamma(A).
\]
We want a step along $v$ to be visible in the $v$-projection and hard
to detect in every observed projection. Noise in $v^\perp$ has exactly
the first property. The following estimate tells us how much noise we
need for the second.

\begin{lemma}\label{lem:transverse}
Let $Z$ be uniform on the ball of radius $r>0$ centered at the origin
in $v^\perp$. For $u\in A$ and $h>0$,
\[
 \TV\bigl(\mathcal L(\langle u,Z\rangle),
          \mathcal L(\langle u,Z+hv\rangle)\bigr)
 \le \frac{C_d h|\langle u,v\rangle|}
          {r\sqrt{1-\langle u,v\rangle^2}} .
\]
\end{lemma}

\begin{proof}
Put $b=r\sqrt{1-\langle u,v\rangle^2}$. By rotational symmetry,
$\langle u,Z\rangle$ has the law of $b$ times the first coordinate
of a uniform point in the unit ball of $\R^{d-1}$. Taking sections
perpendicular to that coordinate gives the density
\[
 g(t)=\frac{C_d}{b}\left(1-\frac{t^2}{b^2}\right)^{(d-2)/2},
 \qquad |t|<b,
\]
and zero elsewhere. Here $C_d$ is the normalizing constant, equal
to $1/2$ when $d=2$. Since $g$ is even and is nonincreasing on $[0,\infty)$,
the total variation distance to its translate by $z$ is
$\int_{-|z|/2}^{|z|/2}g(t)\,dt\le |z|g(0)$. Indeed, for $z>0$ the
difference $g(t)-g(t-z)$ is nonnegative to the left of $z/2$ and
nonpositive to the right. Take $z=h\langle u,v\rangle$.
\end{proof}

\subsection{Conditioning on parity}

Fix $m\ge1$. With $C_d$ as in the preceding proof, set
\[
 L_A=\max\{1,2C_d/\gamma(A)\},\qquad
 h_m=\frac{R}{2m(1+L_A)} .
\]
Let $Z_1,\ldots,Z_m$ be independent copies of the noise in
Lemma~\ref{lem:transverse} with radius $L_A h_m$. Let $\theta_1,\ldots,\theta_m$ be independent fair bits, independent
of the noise, and form
\[
 S_m=\sum_{i=1}^m(Z_i+\theta_i h_m v).
\]
Let $P_m$ and $Q_m$ be the laws of $S_m$ given that $\sum_i\theta_i$
is even or odd, respectively. To compute their difference, write
$\alpha_0$ and $\alpha_1$ for the laws of $Z_1$ and $Z_1+h_m v$.
Each bit string has conditional probability $2^{1-m}$ under its own
parity. Expanding the convolution power with alternating signs gives
\begin{equation}\label{eq:parity-diff}
P_m-Q_m=2^{1-m}\,(\alpha_0-\alpha_1)^{*m}.
\end{equation}
As $\|S_m\|\le m h_m L_A+m h_m=R/2$, both laws lie in
$\cP(B_{R/2})$. This leaves room for convolution in
Section~\ref{sec:sobolev}.

\begin{proposition}
\label{prop:cancellation}
For every $u\in A$,
\[
\|\pi_uP_m-\pi_uQ_m\|_{\mathrm{var}}\le2^{1-m},
\qquad\text{hence}\qquad
\Delta_A(P_m,Q_m)\le R\,2^{-m}.
\]
\end{proposition}

\begin{proof}
By Lemma~\ref{lem:transverse} and the choice of $L_A$,
$\TV(\pi_u\alpha_0,\pi_u\alpha_1)\le1/2$. Projection commutes with
convolution, so \eqref{eq:parity-diff} and submultiplicativity give
\[
\|\pi_uP_m-\pi_uQ_m\|_{\mathrm{var}}
\le2^{1-m}\|\pi_u\alpha_0-\pi_u\alpha_1\|_{\mathrm{var}}^{\,m}
\le2^{1-m}.
\]
Both projections live on an interval of diameter $\le R$, so
$W_1\le R\,\TV=\tfrac R2\|\cdot\|_{\mathrm{var}}\le R2^{-m}$.
\end{proof}

\Needspace{8\baselineskip}
\begin{proposition}
\label{prop:separation}
For every $m\ge1$,
\[
 W_1(P_m,Q_m)=W_1(\pi_vP_m,\pi_vQ_m)=h_m
 \ge \frac{c_d\,\gamma(A)\,R}{m}.
\]
\end{proposition}

\begin{proof}
Along $v$ the two projected laws are supported on the even and odd sites of the
lattice $h_m\mathbb Z$, since $\langle Z_i,v\rangle=0$.
Every coupling therefore has projected cost at least $h_m$.
Conversely, start with the bits conditional on even parity and flip
the first bit, leaving all $Z_i$ unchanged. This bijection sends
the uniform distribution on even strings to the uniform distribution
on odd strings. The two sums differ by $\pm h_m v$. Thus
\[
 h_m\le W_1(\pi_vP_m,\pi_vQ_m)\le W_1(P_m,Q_m)\le h_m.
\]
Finally, $(1+L_A)\gamma(A)\le 2+2C_d$, which gives the lower bound.
\end{proof}

\begin{remark}
Increasing the noise radius to $Lh_m$ and using
$h_m=R/[2m(1+L)]$ for $L>L_A$ gives the sharper bound
$\TV(\pi_uP_m,\pi_uQ_m)\le
(C_d|\langle u,v\rangle|/(L\gamma(A)))^m$.
If all observed directions are perpendicular to $v$, the projections
coincide exactly.
\end{remark}

\subsection{From the parity pairs to the inverse modulus}

\begin{theorem}\label{thm:lower}
If $A$ leaves an angular gap, then for every $0<\eps\le R/2$,
\[
\omega_{A,R}(\eps)\ge
c_d\,\gamma(A)\,\frac{R}{1+\log(R/\eps)}.
\]
In particular no uniform H\"older comparison
$W_1\le CR^{1-\alpha}\Delta_A^\alpha$ can hold on $\cP(B_R)$.
\end{theorem}

\begin{proof}
Take $m=\lceil\log_2(R/\eps)\rceil$. Propositions~\ref{prop:cancellation}
and~\ref{prop:separation} give
\[
 \Delta_A(P_m,Q_m)\le R2^{-m}\le\eps,\qquad
 W_1(P_m,Q_m)\ge\frac{c_d\gamma(A)R}{1+\log_2(R/\eps)}.
\]
This proves the bound. For every $\alpha>0$ the right-hand side
divided by $R^{1-\alpha}\eps^\alpha$ tends to infinity as $\eps\downarrow0$.
\end{proof}

\begin{proof}[Proof of Theorem~\ref{thm:main}]
Combine Theorems~\ref{thm:upper} and~\ref{thm:lower}.
\end{proof}

\begin{proof}[Proof of Theorem~\ref{thm:dichotomy}]
If $A^\pm=\Sph$, apply Remark~\ref{rem:sym} and \eqref{eq:BG-intro}.
Otherwise Theorem~\ref{thm:lower} rules out every positive exponent.
\end{proof}

\begin{remark}
\label{rem:smooth}
Convolve both laws with a common smooth probability density supported
in $B_{\eta h_m}$, where $0<\eta<1/4$. Adding the same independent
noise contracts each projected $W_1$ and decreases the original
separation by at most $2\eta h_m$ by the triangle inequality.
The supports stay in $B_R$. Thus Theorem~\ref{thm:lower} holds even
for smooth compactly supported densities. There is no uniform bound on
the Sobolev norms in this argument. The next section imposes such a bound.
\end{remark}

\section{Sobolev classes}\label{sec:sobolev}

We use the norm
\[
 \|f\|_{H^s}^2=(2\pi)^{-d}\int_{\R^d}(1+\|\xi\|^2)^s
 |\widehat f(\xi)|^2\,d\xi .
\]
Recall that $\cF_{s,M}(R)$ consists of laws on $B_R$ whose densities
satisfy $\|R^d f(R\,\cdot)\|_{H^s}\le M$. This makes dilation by
$1/R$ a bijection onto $\cF_{s,M}(1)$. The threshold for the class
to be nonempty is therefore independent of $R$ and equals
\[
 \Mstar:=\inf\{\|f\|_{H^s}:f\in H^s(\R^d),\
 f\,dx\in\cP(B_1)\},\qquad s\ge0 .
\]

\begin{lemma}
\label{lem:sob-compact}
The infimum defining $\Mstar$ is attained by a unique density $f_*$ and
$0<|B_1|^{-1/2}\le\Mstar<\infty$. For every $s\ge0$, $R>0$ and
$\Mstar\le M<\infty$, the set $\cF_{s,M}(R)$ is compact for $W_1$.
It is a singleton for $M=\Mstar$ and empty for $M<\Mstar$.
\end{lemma}

\begin{proof}
Work at $R=1$. Cauchy--Schwarz gives
$1\le |B_1|^{1/2}\|f\|_2\le |B_1|^{1/2}\|f\|_{H^s}$, and a smooth
probability density supported inside $B_1$ shows finiteness.
For any sequence $f_n\,dx\in\cP(B_1)$ bounded in $H^s$, extract a
subsequence converging weakly in $H^s$ to some $f$. Compactness of
$\cP(B_1)$ gives a further subsequence converging weakly as probability
measures to some $\mu\in\cP(B_1)$.
For every $\varphi\in C_c^\infty(\R^d)$, weak $H^s$ convergence gives
$\int f_n\varphi\to\int f\varphi$, whereas weak convergence of measures
gives $\int f_n\varphi\to\int\varphi\,d\mu$. Thus $\mu=f\,dx$ in the
sense of distributions. Consequently $f\ge0$, $\int f=1$ and
$\supp f\subset B_1$. Weak lower semicontinuity gives
$\|f\|_{H^s}\le\liminf_n\|f_n\|_{H^s}$ along the subsequence.
Applied to a minimizing sequence, this proves attainment. The admissible
densities form a convex set, and strict convexity of the squared Hilbert
norm gives uniqueness. Applied to a sequence in a fixed ball, the same
argument gives compactness because weak convergence on $B_1$ is
equivalent to $W_1$ convergence. Dilation gives the claims for $R>0$.
\end{proof}

For $s=0$ the minimizer is the uniform density on $B_1$ and
$\Mstar=|B_1|^{-1/2}$. In what follows $\Mstar\le M<\infty$.

\subsection{Upper bound}

\begin{theorem}\label{thm:sob-upper}
Let $s\ge0$, $M\ge\Mstar$ and $\Lambda(A)<\infty$. Then for $\eps>0$,
\[
\omega^{(s,M)}_{A,R}(\eps)
\le
C_{d,s,A}R\min\left\{1,
\frac{M}{[1+\log_+(MR/\eps)]^{s+1}}\right\}.
\]
\end{theorem}

\begin{proof}
By scaling take $R=1$. For two admissible densities $f,g$, put
$\Phi=\widehat f-\widehat g$ and $\Delta=\Delta_A(f\,dx,g\,dx)$. If
$\Delta=0$, Theorem~\ref{thm:upper} gives equality of the laws.
For any $1$-Lipschitz test function, subtract its value at the origin
and multiply by the fixed cutoff from Lemma~\ref{lem:smoothing} at $R=1$. The resulting function has $H^1$ norm bounded only in terms of
$d$, so $H^{-1}$--$H^1$ duality gives
$W_1(f\,dx,g\,dx)\le C_d\|f-g\|_{H^{-1}(\R^d)}$.
For $T\ge1$, split the Fourier integral defining the $H^{-1}$ norm at
frequency $T$. On $\{\|\xi\|\le T\}$, Lemma~\ref{lem:char} and
$\|\xi\|^2/(1+\|\xi\|^2)\le1$ yield
\[
\int_{\|\xi\|\le T}
\frac{|\Phi(\xi)|^2}{1+\|\xi\|^2}\,d\xi
\le C_{d,A}\Delta^2T^d e^{2\Lambda(A)T}.
\]
On the complement, since $\|f-g\|_{H^s}\le2M$,
\[
\int_{\|\xi\|>T}
\frac{|\Phi(\xi)|^2}{1+\|\xi\|^2}\,d\xi
\le C M^2T^{-2(s+1)}.
\]
Consequently,
\[
W_1(f\,dx,g\,dx)
\le C_{d,s,A}\bigl(\Delta T^{d/2}e^{\Lambda(A)T}
+MT^{-(s+1)}\bigr).
\]
Suppose $\Delta>0$ and set $x=\log(M/\Delta)$. If $x\le 4\Lambda(A)$,
use $W_1\le2$ and $W_1\le C_d\|f-g\|_{H^{-1}}\le2C_dM$.
Otherwise, take $T=x/[2\Lambda(A)]$. The low-frequency term is
$MT^{d/2}e^{-x/2}$. Its ratio to $MT^{-(s+1)}$ is bounded because
$T^{d/2+s+1}e^{-x/2}$ is bounded. Combining this with $W_1\le2$ gives the asserted estimate
with $\Delta$ in place of $\eps$ and $R=1$. The right-hand side is
nondecreasing in $\Delta$. Taking the supremum and using
$\omega^{(s,M)}_{A,R}(\eps)=R\omega^{(s,M)}_{A,1}(\eps/R)$ completes
the proof.
\end{proof}

\subsection{Convolution with an oscillating density}

The lower bound requires a regularization which preserves separation
at the lattice scale and costs at most order $m^s$ in $H^s$.
The parity identity makes this possible using a kernel whose support
has fixed size. Work at $R=1$ with $P_m,Q_m,h_m,v$ from
Section~\ref{sec:lower}. Set
\[
 \lambda_m=\frac{\pi}{h_m}=2\pi m(L_A+1).
\]
For $z$ in the support of $P_m$ or $Q_m$, the phase
$\lambda_m\langle v,z\rangle$ is an even or odd multiple of $\pi$,
respectively. Consequently, for every $y\in\R^d$,
\begin{equation}\label{eq:phase}
 \sin(\lambda_m\langle v,z+y\rangle)=
 \begin{cases}
  \phantom{-}\sin(\lambda_m\langle v,y\rangle),&z\in\supp P_m,\\
  -\sin(\lambda_m\langle v,y\rangle),&z\in\supp Q_m .
 \end{cases}
\end{equation}

\begin{proposition}\label{prop:osc}
Suppose that $A^\pm\ne\Sph$, $s\ge0$ and $M>\Mstar$. For each $m\ge1$
there are $\mu_m,\nu_m\in\cF_{s,M}(1)$ such that
\begin{align}
 W_1(\mu_m,\nu_m)
 &\ge c_{d,s}\min\{1,M-\Mstar\}
       \left(\frac{\gamma(A)}{m}\right)^{s+1},
 \label{eq:oscsep}\\
 \sup_{u\in A}\TV(\pi_u\mu_m,\pi_u\nu_m)&\le 2^{-m},
 \qquad \Delta_A(\mu_m,\nu_m)\le 2^{1-m}.
 \label{eq:osctv}
\end{align}
\end{proposition}

\begin{proof}
Choose once and for all a radial smooth probability density $\phi$
supported inside $B_{1/4}$ and positive on some open ball. Write
$\Psi_m(y)=\sin(\lambda_m\langle v,y\rangle)$ and set
\[
 k_m(y)=\phi(y)\bigl(1+\tfrac12 \Psi_m(y)\bigr),\qquad
 P'_m=P_m*(k_m\,dy),\qquad Q'_m=Q_m*(k_m\,dy).
\]
The kernel is nonnegative and integrates to one, since $\phi$ is even
and $\Psi_m$ is odd. Both convolutions are supported in $B_{3/4}$.
Projection commutes with convolution, and convolution with a probability
measure contracts variation. Hence Proposition~\ref{prop:cancellation}
gives
\begin{equation}\label{eq:contraction}
 \sup_{u\in A}\TV(\pi_u P'_m,\pi_u Q'_m)\le 2^{-m}.
\end{equation}

The function $\Psi_m/\lambda_m$ is $1$-Lipschitz. Integrating
\eqref{eq:phase} with respect to the two laws and the kernel gives
\begin{align}
 W_1(P'_m,Q'_m)
 &\ge \frac{1}{\lambda_m}\int \Psi_m\,d(P'_m-Q'_m)
 =\frac{2}{\lambda_m}\int \Psi_m(y) k_m(y)\,dy \notag\\
 &=\frac{1}{\lambda_m}\int \Psi_m(y)^2\phi(y)\,dy
 =\frac{1-\operatorname{Re}\widehat\phi(2\lambda_m v)}{2\lambda_m}.
 \label{eq:sine-test}
\end{align}
Write $\widehat\phi(\xi)=\Phi_0(\|\xi\|)$ by radiality. For $r>0$,
\[
 1-\Phi_0(r)=\int(1-\cos(ry_1))\phi(y)\,dy>0,
\]
since $\phi$ is positive on an open ball. Continuity and the
Riemann--Lebesgue lemma give $c_\phi:=\inf_{r\ge8\pi}(1-\Phi_0(r))>0$.
As $2\lambda_m\ge8\pi$, \eqref{eq:sine-test} yields
$W_1(P'_m,Q'_m)\ge c_\phi/(2\lambda_m)$ uniformly in the choice of $v$.

To bound the Sobolev norm, note that
\[
 \widehat k_m(\xi)=\widehat\phi(\xi)+
 \frac{\widehat\phi(\xi-\lambda_m v)-\widehat\phi(\xi+\lambda_m v)}{4i}.
\]
Since $1+\|\xi\pm\lambda_m v\|^2
\le 2(1+\|\xi\|^2)(1+\lambda_m^2)$, we have
$\|k_m\|_{H^s}\le C_{d,s}\lambda_m^s$ for every real $s\ge0$.
The densities $p'_m,q'_m$ of $P'_m,Q'_m$ satisfy the same bound because
$|\widehat P_m|,|\widehat Q_m|\le1$.

Let $\mu_*=f_*\,dx$ be the minimizing law in
Lemma~\ref{lem:sob-compact}. Taking $C_{d,s}\ge1$ as above, define
\[
 b_0=\min\{1,(M-\Mstar)/C_{d,s}\},\qquad
 t_m=b_0\lambda_m^{-s},
\]
\[
 \mu_m=(1-t_m)\mu_*+t_m P'_m,\qquad
 \nu_m=(1-t_m)\mu_*+t_m Q'_m .
\]
These are convex combinations. The two density norms are at most
$(1-t_m)\Mstar+t_m C_{d,s}\lambda_m^s\le M$.
Their signed difference is $t_m(P'_m-Q'_m)$, so Kantorovich duality
and \eqref{eq:sine-test} yield
\[
 W_1(\mu_m,\nu_m)=t_m W_1(P'_m,Q'_m)
 \ge c_d b_0\lambda_m^{-(s+1)}.
\]
Now $\lambda_m^{-1}=h_m/\pi\ge c_d\gamma(A)/m$ by
Proposition~\ref{prop:separation}. This proves \eqref{eq:oscsep}.
Equation~\eqref{eq:contraction} gives the projected total variation
bound after multiplication by $t_m\le1$. The final bound follows from
the diameter of $[-1,1]$.
\end{proof}

\begin{theorem}\label{thm:sob-lower}
If $A^\pm\ne\Sph$, $s\ge0$, $M>\Mstar$ and $0<\eps\le R/2$, then
\[
 \omega^{(s,M)}_{A,R}(\eps)
 \ge c_{d,s}\min\{1,M-\Mstar\} R
 \left(\frac{\gamma(A)}{1+\log(R/\eps)}\right)^{s+1}.
\]
\end{theorem}

\begin{proof}
Take $m=\lceil\log_2(2R/\eps)\rceil$ in Proposition~\ref{prop:osc}
and dilate the two laws by $R$. Their projected discrepancy is at
most $R2^{1-m}\le\eps$, and their separation is multiplied by $R$.
Use $m\le C[1+\log(R/\eps)]$.
\end{proof}

For fixed $M>\Mstar$, the quantities $1+\log_+(MR/\eps)$ and
$1+\log(R/\eps)$ are comparable on $0<\eps\le R/2$, with constants
depending on $M$. Theorems~\ref{thm:sob-upper} and~\ref{thm:sob-lower}
therefore prove the deterministic assertion of
Theorem~\ref{thm:sob-intro}. The statistical assertion follows in
Section~\ref{sec:statistics}.

\begin{remark}
The exponential decay in \eqref{eq:osctv} comes from the parity
identity before regularization. The smooth compactly supported density
$\phi$ enters the separation estimate through the bound
\[
 \inf_{\|\xi\|\ge8\pi}(1-\operatorname{Re}\widehat\phi(\xi))>0.
\]
No exponential decay of its Fourier transform is required.
\end{remark}

\section{Minimax estimation from random limited-angle projections}
\label{sec:statistics}

In model~\eqref{eq:experiment-intro}, let $A$ be Borel with $\rho(A)=1$.
The law of one observation is
$\mathbb P_\mu(du,dy)=\rho(du)\,\pi_u\mu(dy)$.
We take the infimum over measurable
estimators taking values in $\cP(B_R)$. Indeed, the nearest-point
projection $p_R$ onto $B_R$ is $1$-Lipschitz and fixes $B_R$, so
$W_1((p_R)_\#\nu,\mu)\le W_1(\nu,\mu)$ for every such $\mu$.

\begin{assumption}\label{ass:partition}
Fix a nonempty Borel set $A_0\subseteq A$ and put $q=d-1$.
There exist $c_0>0$ and $0<h_0\le1$ such that for each $0<h<h_0$
we are given a finite Borel partition $(C_{j,h})_{j=1}^{N_h}$ of $A_0$
with representatives $u_{j,h}\in C_{j,h}$,
\[
 \diam(C_{j,h})\le h,\qquad 
 \rho(C_{j,h})\ge c_0h^q\quad(1\le j\le N_h).
\]
\end{assumption}

Disjointness gives $N_hc_0h^q\le\rho(A_0)\le1$. Only the partitions
and their representatives enter the criterion below. Constants in the
statistical upper bounds may depend on the chosen partition parameters.

\begin{remark}\label{rem:cap-design}
Assumption~\ref{ass:partition} holds with $A_0=A$ when
\[
A=\{u\in\Sph:\langle u,e\rangle\ge\tau\},
\qquad e\in\Sph,\quad -1<\tau<1,
\]
and $\rho$ is normalized surface measure on $A$. Indeed, take a maximal
$h/2$-separated net for geodesic distance and its Voronoi cells in $A$,
breaking ties by index. Each cell lies in the closed geodesic ball of
radius $h/2$ about its center and contains the intersection of $A$ with
the corresponding open ball of radius $h/4$. These smaller open balls
are disjoint. Spherical ball volumes are comparable to $h^q$, and the
uniform interior cone condition for the cap gives the same lower bound,
up to a constant, for the intersections. Thus the required diameter
and mass bounds hold. The same argument applies to closures of Lipschitz spherical domains
with design density bounded below by a positive constant.
The Euclidean distance is bounded by the geodesic distance.
If the design density on a cap tends to zero at its boundary but is
bounded below on a smaller closed cap of positive radius, take that
smaller cap as $A_0$.
For the cap, an angular gap occurs precisely when $\tau>0$.

The partition condition alone implies neither identification nor an
angular gap. See Remark~\ref{rem:counter}.
\end{remark}

\subsection{Lower bound}

\begin{proposition}\label{prop:lecam}
If $A$ leaves an angular gap, then for all $n$,
\[
\inf_{\widehat\mu_n}\sup_{\mu\in\cP(B_R)}
\mathbb E_\mu W_1(\widehat\mu_n,\mu)
\ge c_{d,A}\,\frac{R}{\log(en)}.
\]
\end{proposition}

\begin{proof}
For any laws $P,Q$ on $B_R$ and any Borel event $D$ in the observation
space, integrate the difference of the two conditional probabilities of
$D_u=\{y:(u,y)\in D\}$ against the common law $\rho$. This gives
\begin{equation}\label{eq:tvobs}
 \TV(\mathbb P_P^{\otimes n},\mathbb P_Q^{\otimes n})
 \le n\,\TV(\mathbb P_P,\mathbb P_Q)
 \le n\sup_{u\in A}\TV(\pi_uP,\pi_uQ),
\end{equation}
where the first inequality follows by telescoping the two products.
For $P=P_m$, $Q=Q_m$, Proposition~\ref{prop:cancellation} bounds
\eqref{eq:tvobs} by $n2^{-m}$. Choose $m=\lceil\log_2(2n)\rceil$,
so this is at most $1/2$.

For any two laws $P,Q$, integrating the triangle inequality for the
two losses against the common part of the sample laws gives the
two-point bound (see also \cite[Chapter~2]{Tsybakov})
\begin{equation}\label{eq:twopoint}
 \max_{\mu\in\{P,Q\}}\mathbb E_\mu W_1(\widehat\mu_n,\mu)
 \ge \tfrac12 W_1(P,Q)
 \bigl(1-\TV(\mathbb P_P^{\otimes n},\mathbb P_Q^{\otimes n})\bigr).
\end{equation}
Indeed, the common part has density equal to the minimum of the two
densities relative to their sum, and its mass is one minus their
total variation distance. Applying \eqref{eq:twopoint} yields
\[
 \max_{\mu\in\{P_m,Q_m\}}\mathbb E_\mu W_1(\widehat\mu_n,\mu)
 \ge h_m/4\ge c_d\gamma(A)R/\log(en).\qedhere
\]
\end{proof}

\subsection{Estimating the projected laws}

Under a nonatomic design, the sampled directions are almost surely distinct. We pool
responses from nearby directions and fit a single law to all the
resulting empirical distributions.

Fix $0<h<h_0$ in Assumption~\ref{ass:partition}. For this bandwidth
write $C_j,u_j$ for the cells and their representatives. Let $n_j$
count the observations with $U_i\in C_j$ and let $\widehat G_j$ be
the empirical law of the corresponding responses, or $\delta_0$ if
$n_j=0$. We discard observations outside $A_0$.

Let $\mathcal K\subseteq\cP(B_R)$ be any nonempty class containing
the true law. Choose $\widehat\mu_{n,h}\in\mathcal K$ to minimize
\[
 L(\nu)=\max_{1\le j\le N_h}W_1(\pi_{u_j}\nu,\widehat G_j)
\]
up to an error of $Rn^{-2}$. For measurability, fix a countable
dense sequence in $\mathcal K$ and take the first member within
$Rn^{-2}$ of the infimum over the sequence. This is possible because
$\cP(B_R)$ is separable, $L$ is measurable in the data for each fixed
$\nu$, and projection contraction makes $L$ $1$-Lipschitz in $\nu$.
In particular the two infima agree.

\begin{proposition}
\label{prop:projective}
Under Assumption~\ref{ass:partition}, there are $C,c>0$ depending only
on the design constants such that, for $0<\delta<1/2$, $0<h<h_0$ and
$nh^q\ge C\log(N_h/\delta)$,
\[
 \sup_{\mu\in\mathcal K}\mathbb P_\mu^{\otimes n}\left\{
 \Delta_{A_0}(\widehat\mu_{n,h},\mu)>
 CR\left(h+\sqrt{\frac{\log(N_h/\delta)}{nh^q}}\right)\right\}
 \le\delta+N_he^{-cnh^q}.
\]
\end{proposition}

\begin{proof}
Let $G_j$ be the conditional law of $Y_i$ given $U_i\in C_j$.
Conditional on the cell labels of all observations, with a separate
label for directions outside $A_0$, the responses in each occupied
cell $j$ are independent with law $G_j$. This follows by factoring
the joint probabilities over observations, since each label depends
only on the corresponding direction. The Dvoretzky--Kiefer--Wolfowitz inequality
\cite{Massart} applies given the cell indices, even for atomic laws.
Indeed, for any distribution function $F$ one can realize a sample
as $F^{-1}(V_i)$ using the generalized inverse and independent
uniform variables on $(0,1)$. Since $F^{-1}(V_i)\le t$ exactly when
$V_i\le F(t)$, the empirical distribution function is
$\mathbb G_k\circ F$ for a sample of size $k$, where $\mathbb G_k$
is the uniform empirical distribution function. Thus
\[
 \|\mathbb G_k\circ F-F\|_\infty
 \le\sup_{0\le z\le1}|\mathbb G_k(z)-z|.
\]
We apply the uniform bound in each occupied cell with $j\ge1$. Since
$W_1(\alpha,\beta)\le2R\|F_\alpha-F_\beta\|_\infty$ on $[-R,R]$,
a union bound followed by integration over the indices gives,
with probability at least $1-\delta$,
\[
 W_1(\widehat G_j,G_j)
 \le 2R\sqrt{\frac{\log(2N_h/\delta)}{2n_j}}
 \quad\text{for every } 1\le j\le N_h\text{ with }n_j>0 .
\]
By the binomial Chernoff bound,
$\mathbb P_\mu^{\otimes n}(\exists\,1\le j\le N_h:\ n_j<c_0nh^q/2)
\le N_h\exp(-c_0nh^q/8)$.
Thus, except on a set of probability at most
$\delta+N_h\exp(-c_0nh^q/8)$, every cell contains at least $c_0nh^q/2$
observations and the preceding empirical bounds hold. On this event,
\[
 W_1(\widehat G_j,G_j)
 \le 2R\sqrt{\frac{\log(2N_h/\delta)}{c_0nh^q}}
 \le 2R\sqrt{\frac{2\log(N_h/\delta)}{c_0nh^q}}
 =:e,
\]
since $N_h/\delta>2$.

To bound the bias, condition on $U_i\in C_j$ and use the same $X_i$
for $Y_i$ and $\langle u_j,X_i\rangle$. Independence leaves the law of
$X_i$ unchanged, and the responses differ by at most $Rh$. Hence
$W_1(G_j,\pi_{u_j}\mu)\le Rh$. It follows that $L(\mu)\le Rh+e$.
Since $L(\widehat\mu_{n,h})\le L(\mu)+Rn^{-2}$, we obtain
\[
\max_jW_1(\pi_{u_j}\widehat\mu_{n,h},\pi_{u_j}\mu)
\le2Rh+2e+Rn^{-2}.
\]
For $u\in C_j$, the $R$-Lipschitz dependence of each projected law
on the direction adds at most $2Rh$. Thus
$\Delta_{A_0}(\widehat\mu_{n,h},\mu)\le4Rh+2e+Rn^{-2}$.
Taking $C$ large enough in the sample size condition gives $nh^q\ge1$.
Hence $h\ge n^{-1/q}\ge n^{-2}$, which absorbs the last term.
\end{proof}

\begin{proof}[Proof of Theorem~\ref{thm:minimax-intro}]
Proposition~\ref{prop:lecam} gives the lower bound. For the upper bound,
take $\mathcal K=\cP(B_R)$ and
\[
 h_n=\min\{h_0/2,(\log(en)/n)^{1/(d+1)}\}.
\]
For large $n$, take $\delta=n^{-2}$ and $h=h_n=(\log(en)/n)^{1/(q+2)}$.
Since $N_h\le c_0^{-1}h^{-q}$,
\[
 \log(N_h/\delta)\le C\log(en),\qquad
 nh^q=n^{2/(q+2)}[\log(en)]^{q/(q+2)}.
\]
Thus the sample size condition in Proposition~\ref{prop:projective}
holds and $N_h e^{-cnh^q}\le n^{-2}$ for all large $n$.
Since $nh^{q+2}=\log(en)$, the proposition gives
\begin{equation}\label{eq:good}
 \Delta_{A_0}(\widehat\mu_{n,h_n},\mu)\le CRh_n
 \quad\text{with probability at least }1-2n^{-2},
 \quad\mu\in\mathcal K .
\end{equation}
On this event, $1+\log_+(1/(Ch_n))\gtrsim\log(en)$ for large $n$,
so Theorem~\ref{thm:upper} applied to $A_0$ gives a loss at most $C'R/\log(en)$.
The complementary event contributes at most $4Rn^{-2}$ to the risk.
For the remaining finitely many $n$, enlarge the constant using
$W_1\le2R$.
\end{proof}

\Needspace{11\baselineskip}
\begin{corollary}\label{cor:sob-minimax}
Let $s\ge0$, $M\ge\Mstar$ and $n\ge1$. Write
\[
 \mathcal R_n(s,M):=\inf_{\widehat\mu_n}
 \sup_{\mu\in\cF_{s,M}(R)}\mathbb E_\mu W_1(\widehat\mu_n,\mu).
\]
\begin{enumerate}[label=(\roman*)]
\item If $\Lambda(A_0)<\infty$ and Assumption~\ref{ass:partition} holds, then
\[
 \mathcal R_n(s,M)
 \le C_{d,s,A,A_0,c_0,h_0}\,R M [\log(en)]^{-(s+1)} .
\]
\item If $A^\pm\ne\Sph$ and $M>\Mstar$, then every design with $\rho(A)=1$
satisfies
\[
 \mathcal R_n(s,M)\ge
 c_{d,s}\min\{1,M-\Mstar\}\,R
 \left(\frac{\gamma(A)}{\log(en)}\right)^{s+1}.
\]
\end{enumerate}
For $M=\Mstar$ the risk is zero for any design.
\end{corollary}

\begin{proof}
For (i) take $\mathcal K=\cF_{s,M}(R)$. Both the truth and the estimator
belong to this class. On the event in \eqref{eq:good}, apply
Theorem~\ref{thm:sob-upper} to $A_0$ and use
\[
 1+\log_+\!\left(\frac{M}{Ch_n}\right)
 \ge 1+\log_+\!\left(\frac{|B_1|^{-1/2}}{Ch_n}\right)
 \gtrsim_{d,A_0,c_0,h_0}\log(en)
\]
for large $n$. The exceptional risk is bounded by $4Rn^{-2}$,
which is $O_{d,s}(RM[\log(en)]^{-(s+1)})$ since
$M\ge|B_1|^{-1/2}$. The same lower bound on $M$ allows us to cover
the finitely many smaller sample sizes uniformly in $M$.

For (ii) dilate the pair of Proposition~\ref{prop:osc} by $R$ and
take $m=\lceil\log_2(2n)\rceil$. Dilation preserves projected total
variation and multiplies the separation in $W_1$ by $R$.
Equations~\eqref{eq:osctv} and~\eqref{eq:tvobs} bound the sample
total variation distance by $n2^{-m}\le1/2$.
Apply \eqref{eq:twopoint} and \eqref{eq:oscsep}. The singleton case
follows from Lemma~\ref{lem:sob-compact}. This proves the statistical assertion of
Theorem~\ref{thm:sob-intro}.
\end{proof}

\begin{example}[A singular design in the plane]\label{ex:cantor}
Let $K\subset[0,1]$ be the middle-thirds Cantor set and put
\[
 u(t)=\frac{(1,t)}{\sqrt{1+t^2}},\qquad A=A_0=u(K).
\]
The map $u$ is $1$-Lipschitz and its image lies in an arc of length
$\pi/4$. Thus $\sigma(A^\pm)=0$ and $A$ leaves an angular gap.
Nevertheless, $\Lambda(A)<\infty$.

To see this, let $p$ be homogeneous of degree $m\ge1$. Choose the
smallest $k$ with $N=2^k\ge m+1$, so $N\le2m$. Take the left endpoints
of the $N$ basic intervals at level $k$. For any one endpoint $t_i$,
exactly $2^{k-j}$ others first separate from it at level $j$, each at
distance at least $3^{-j}$. Select any $m+1$ endpoints and relabel
them $t_0,\ldots,t_m$. Since all distances are at most one,
\[
 \prod_{\ell\ne i}|t_i-t_\ell|
 \ge 3^{-\sum_{j=1}^k j2^{k-j}}\ge 3^{-2N}\ge 3^{-4m}.
\]
Lagrange interpolation of $p(1,t)$ followed by homogenization gives
\[
 p(x,y)=\sum_{i=0}^m p(1,t_i)
 \prod_{\ell\ne i}\frac{y-t_\ell x}{t_i-t_\ell}.
\]
On the unit circle $|y-t_\ell x|\le\sqrt2$, while
$|p(1,t_i)|\le2^{m/2}\sup_A|p|$. Hence
$\sup_{\Sph}|p|\le(m+1)2^m3^{4m}\sup_A|p|\le324^m\sup_A|p|$.

Let $\rho$ be the image under $u$ of the Cantor probability measure
assigning mass $2^{-k}$ to each level-$k$ interval. Given $0<h<1$,
choose $k$ with $3^{-k}\le h<3^{1-k}$. The images of the intersections
of these intervals with $K$ partition $A$ into cells of diameter at most
$h$ and mass $2^{-k}\ge3^{-k}>h/3$. Thus Assumption~\ref{ass:partition}
holds with $q=1$, $c_0=1/3$ and $h_0=1$. Both minimax rates in
Theorems~\ref{thm:minimax-intro} and~\ref{thm:sob-intro} follow.
\end{example}

\begin{remark}\label{rem:counter}
Both examples below take $A_0=A$ and satisfy Assumption~\ref{ass:partition}.
If $A=\{u\}$ and $\rho=\delta_u$, two translates of a smooth density
in a small ball by opposite vectors perpendicular to $u$ have identical
data laws. For a sufficiently large fixed $M$, both belong to
$\cF_{s,M}(R)$ and \eqref{eq:twopoint} bounds the risk away from zero
as $n$ grows. At the other extreme, take $A=\Sph$ and $\rho=\sigma$ on $\Sph$.
Equations~\eqref{eq:good} and~\eqref{eq:BG-intro} bound the risk by
\[
 CR\left(\frac{\log(en)}{n}\right)^{2/((d+1)(d+2))}+4Rn^{-2}
\]
for large $n$, even on $\cP(B_R)$. This precludes a positive lower
bound of inverse logarithmic order on any subclass at full uniform
coverage.
\end{remark}

\section{Projection metrics and countable determining families}
\label{sec:sliced}

The classical sliced-Wasserstein construction averages one-dimensional
transport distances over a reference distribution on directions.  Recent
variants optimize over slicing distributions or use adaptive or dependent
directions \cite{DSW,EBSW,MSW}. General metric and weak-topology properties
of sliced divergences are studied in \cite{Nadjahi}, and sharp full-angle
comparisons for averaged $W_1$ appear in \cite{CFMW}. Here we fix the
slicing distribution and consider how its support affects identification
and stability.

For a probability measure $\rho$ on $\Sph$ and $1\le r<\infty$, define
\[
\RSW_{\rho,r}(\mu,\nu):=
\left(\int_{\Sph}W_1(\pi_u\mu,\pi_u\nu)^r\,\rho(du)\right)^{1/r}.
\]
The exponent $r$ aggregates the distances over directions. Each
projected distance is $W_1$.

\begin{proposition}\label{prop:sliced-metric}
If $\supp\rho$ is contained in no zero set of a nonzero homogeneous
polynomial, then $\RSW_{\rho,r}$ is a metric on $\cP(K)$ inducing
the $W_1$ topology for every compact $K\subset\R^d$. For each compact
$K$ with nonempty interior this condition is also necessary.
\end{proposition}

\begin{proof}
Symmetry is immediate, and the triangle inequality follows from the
triangle inequality for $W_1$ and Minkowski's inequality. If
$\RSW_{\rho,r}(\mu,\nu)=0$, angular continuity
(Remark~\ref{rem:sym}) upgrades $\rho$-a.e.\ equality of projections to
equality on all of $\supp\rho$, and the sharp qualitative theorem
\cite{CFR} gives $\mu=\nu$. Since projections contract $W_1$,
$\RSW_{\rho,r}\le W_1$. The identity from the compact metric space
$(\cP(K),W_1)$ to $(\cP(K),\RSW_{\rho,r})$ is therefore a continuous
bijection onto a Hausdorff space and hence a homeomorphism.

Conversely, if $\supp\rho\subset Z(p)$, use the construction in
Section~\ref{subsec:regimes} on an open ball contained in $K$.
The two distinct laws have zero $\RSW_{\rho,r}$ distance.
The interior condition matters. For $K$ a line segment, a single
projection injective on the segment suffices.
\end{proof}

\begin{proposition}
\label{prop:sliced-quant}
Suppose there exist a Borel set $A$ with $\sigma(A)>0$ and $\kappa>0$ such that, as measures,
$\rho\ge\kappa\,\mathbf 1_A\,\sigma/\sigma(A)$. Then
\[
W_1(\mu,\nu)\le
\frac{C_{d,A,r,\kappa}\,R}
{1+\log_+\!\bigl(R/\RSW_{\rho,r}(\mu,\nu)\bigr)},
\qquad\mu,\nu\in\cP(B_R).
\]
The right-hand side is interpreted as zero when $\RSW_{\rho,r}=0$.
If $A'=\supp\rho$ leaves an angular gap, the modulus for
$\RSW_{\rho,r}$ has the same logarithmic order. The gap in this
statement concerns $A'$ as a whole, since the domination assumption
allows $\rho$ to charge directions outside $A$.
\end{proposition}

\begin{proof}
Put $\delta=\RSW_{\rho,r}(\mu,\nu)$ and $K_0=(2/\kappa)^{1/r}$.
For $\delta>0$, the domination hypothesis and Markov's inequality give
\[
 B=\{u\in A: W_1(\pi_u\mu,\pi_u\nu)\le K_0\delta\},
 \qquad \sigma(B)\ge\sigma(A)/2 .
\]
If $\delta=0$ the same set has full measure in $A$ by domination.
In either case $\Lambda(B)\le8d/\sigma(A)$ by
Lemma~\ref{lem:remez}. Apply Theorem~\ref{thm:upper} to $B$ and,
for $\delta>0$, use
$1+\log_+(R/\delta)\le(1+\log K_0)(1+\log_+(R/(K_0\delta)))$.
For the lower bound, $\RSW_{\rho,r}\le\Delta_{A'}$.
Thus any pair admissible for the modulus in Theorem~\ref{thm:lower}
with $A'$ in place of $A$ is also admissible for the averaged distance.
\end{proof}

\begin{remark}
Let $K\subset\R^d$ be compact. For directions $(u_j)_{j\ge1}$ and weights $w_j>0$, $\sum_jw_j=1$,
set $D_{\mathbf u,r}(\mu,\nu)^r=\sum_{j\ge1}w_j
W_1(\pi_{u_j}\mu,\pi_{u_j}\nu)^r$ and let
$D_{\mathbf u,r,L}^r$ denote the same sum restricted to $j\le L$.
The functional $D_{\mathbf u,r}$ is a metric on $\cP(K)$
metrizing $W_1$ whenever $\{u_j\}$ is not contained in a homogeneous
algebraic hypersurface. If $K\subset B_R$, its truncations satisfy
$0\le D_{\mathbf u,r}^r-D_{\mathbf u,r,L}^r\le
(2R)^r\sum_{j>L}w_j$.
For an i.i.d.\ sequence drawn from $\rho$, almost surely its closure is
$\supp\rho$. Indeed, each member of a countable base of open sets
having positive $\rho$-mass is hit almost surely, and all sampled
directions belong to the support almost surely. Since polynomial zero
sets are closed, the countable family inherits the stated algebraic
condition whenever $\supp\rho$ satisfies it.
\end{remark}


\begin{thebibliography}{99}
\setlength{\itemsep}{2pt}

\bibitem{BMR}
C.~B\'elisle, J.-C.~Mass\'e and T.~J.~Ransford,
\emph{When is a probability measure determined by infinitely many
projections?}, Ann. Probab. \textbf{25} (1997), no.~2, 767--786.

\bibitem{BG}
S.~G.~Bobkov and F.~G\"otze,
\emph{Quantified Cram\'er--Wold continuity theorem for the Kantorovich
transport distance}, \href{https://arxiv.org/abs/2412.10276v3}{arXiv:2412.10276v3}, version of 13 January 2026.

\bibitem{Boe}
M.~T.~Boedihardjo,
\emph{Sharp bounds for max-sliced Wasserstein distances},
\href{https://arxiv.org/abs/2403.00666}{arXiv:2403.00666}, 2024.

\bibitem{BrudnyiGanzburg}
Yu.~A.~Brudnyi and M.~I.~Ganzburg,
\emph{On an extremal problem for polynomials of $n$ variables},
Math. USSR-Izv. \textbf{7} (1973), no.~2, 345--356.

\bibitem{Caro}
P.~Caro, D.~Dos Santos Ferreira and A.~Ruiz,
\emph{Stability estimates for the Radon transform with restricted data
and applications}, Adv. Math. \textbf{267} (2014), 523--564.

\bibitem{CFMW}
G.~Carlier, A.~Figalli, Q.~M\'erigot and Y.~Wang,
\emph{Sharp comparisons between sliced and standard $1$-Wasserstein
distances}, \href{https://arxiv.org/abs/2510.16465}{arXiv:2510.16465}, 2025.

\bibitem{CH}
A.~Cholaquidis and M.~Hern\'andez-Banadik,
\emph{Weak convergence from projections along a positive-measure set of
directions}, Statist. Probab. Lett. \textbf{239} (2026), 110885.

\bibitem{CramerWold}
H.~Cram\'er and H.~Wold,
\emph{Some theorems on distribution functions},
J. London Math. Soc. s1-\textbf{11} (1936), no.~4, 290--294.

\bibitem{CFR}
J.~A.~Cuesta-Albertos, R.~Fraiman and T.~Ransford,
\emph{A sharp form of the Cram\'er--Wold theorem},
J. Theoret. Probab. \textbf{20} (2007), no.~2, 201--209.

\bibitem{Davison}
M.~E.~Davison,
\emph{The ill-conditioned nature of the limited angle tomography
problem}, SIAM J. Appl. Math. \textbf{43} (1983), no.~2, 428--448.

\bibitem{DiCristoRondi}
M.~Di Cristo and L.~Rondi,
\emph{Examples of exponential instability for elliptic inverse
problems}, \href{https://arxiv.org/abs/math/0303126}{arXiv:math/0303126}, 2003.

\bibitem{FMR}
R.~Fraiman, L.~Moreno and T.~Ransford,
\emph{A quantitative Heppes theorem and multivariate Bernoulli
distributions}, J. R. Stat. Soc. Ser. B Stat. Methodol.
\textbf{85} (2023), no.~2, 293--314.

\bibitem{Gilbert}
W.~M.~Gilbert,
\emph{Projections of probability distributions},
Acta Math. Acad. Sci. Hungar. \textbf{6} (1955), 195--198.

\bibitem{Heppes}
A.~Heppes,
\emph{On the determination of probability distributions of more
dimensions by their projections},
Acta Math. Acad. Sci. Hungar. \textbf{7} (1956), 403--410.

\bibitem{KhalfinKlebanov}
L.~A.~Khalfin and L.~B.~Klebanov,
\emph{A solution of the computer tomography paradox and estimating the
distances between the densities of measures with the same marginals},
Ann. Probab. \textbf{22} (1994), no.~4, 2235--2241.

\bibitem{LZ}
T.~Lim and Y.~Zhang,
\emph{Random basket quotes: minimax distributional recovery and
price estimation}, \href{https://arxiv.org/abs/2611.41688}{arXiv:2611.41688}, 2026.

\bibitem{Mandache}
N.~Mandache,
\emph{Exponential instability in an inverse problem for the
Schr\"odinger equation}, Inverse Problems \textbf{17} (2001), no.~5,
1435--1444.

\bibitem{Massart}
P.~Massart,
\emph{The tight constant in the Dvoretzky--Kiefer--Wolfowitz inequality},
Ann. Probab. \textbf{18} (1990), no.~3, 1269--1283.

\bibitem{Nadjahi}
K.~Nadjahi, A.~Durmus, L.~Chizat, S.~Kolouri, S.~Shahrampour and
U.~\c{S}im\c{s}ekli,
\emph{Statistical and topological properties of sliced probability
divergences}, Advances in Neural Information Processing Systems
\textbf{33} (2020), \href{https://arxiv.org/abs/2003.05783}{arXiv:2003.05783}.

\bibitem{EBSW}
K.~Nguyen and N.~Ho,
\emph{Energy-based sliced Wasserstein distance},
Advances in Neural Information Processing Systems \textbf{36} (2023),
\href{https://arxiv.org/abs/2304.13586}{arXiv:2304.13586}.

\bibitem{DSW}
K.~Nguyen, N.~Ho, T.~Pham and H.~Bui,
\emph{Distributional sliced-Wasserstein and applications to generative
modeling}, International Conference on Learning Representations, 2021,
\href{https://arxiv.org/abs/2002.07367}{arXiv:2002.07367}.

\bibitem{MSW}
K.~Nguyen, T.~Ren and N.~Ho,
\emph{Markovian sliced Wasserstein distances: beyond independent
projections}, Advances in Neural Information Processing Systems
\textbf{36} (2023), \href{https://arxiv.org/abs/2301.03749}{arXiv:2301.03749}.

\bibitem{NS}
J.~Niles-Weed and J.~Shkrob,
\emph{Nearly sharp comparison results for sliced and max-sliced
Wasserstein distances}, \href{https://arxiv.org/abs/2608.13374}{arXiv:2608.13374}, 2026.

\bibitem{Quinto}
E.~T.~Quinto,
\emph{Singularities of the X-ray transform and limited data tomography
in $\mathbb R^2$ and $\mathbb R^3$},
SIAM J. Math. Anal. \textbf{24} (1993), no.~5, 1215--1225.

\bibitem{TM}
F.~Terzioglu and R.~Murray,
\emph{Stability of the $k$-plane transform on measures and
H\"older-type comparisons of Wasserstein metrics},
\href{https://arxiv.org/abs/2605.00375v2}{arXiv:2605.00375v2}, version of 12 June 2026.

\bibitem{Tsybakov}
A.~B.~Tsybakov,
\emph{Introduction to Nonparametric Estimation},
Springer Series in Statistics, Springer, New York, 2009.

\bibitem{Zaitsev}
A.~Yu.~Zaitsev,
\emph{Instability of the inversion of the Radon transform},
J. Math. Sci. (N.Y.) \textbf{88} (1998), no.~1, 53--58.

\bibitem{Zighem}
A.~Zighem,
\emph{Sharp comparisons of Wasserstein distances with their sliced variants},
\href{https://arxiv.org/abs/2612.02888}{arXiv:2612.02888}, 2026.

\end{thebibliography}
\end{document}